\documentclass[12pt,letterpaper]{article}

\usepackage[margin=1in]{geometry}
\usepackage[T1]{fontenc}
\usepackage{lmodern}
\usepackage{microtype}
\usepackage{amsmath,amssymb,amsthm,mathrsfs,mathtools,bm}
\usepackage{graphicx,booktabs}
\usepackage{enumitem}
\usepackage[round,authoryear]{natbib}
\usepackage[colorlinks=true,linkcolor=blue,citecolor=blue,urlcolor=blue]{hyperref}

\setlist[enumerate,1]{label=(\alph*),ref=\alph*}
\setlist[enumerate,2]{label=(\roman*),ref=\roman*}

\theoremstyle{plain}
\newtheorem{theorem}{Theorem}
\newtheorem{proposition}{Proposition}
\newtheorem{corollary}{Corollary}

\theoremstyle{definition}
\newtheorem{remark}{Remark}
\newtheorem{example}{Example}
\newtheorem{assumption}{Assumption}
\newtheorem{definition}{Definition}

\newcommand{\Hh}{\mathbb H}
\newcommand{\Dd}{\mathcal D}
\newcommand{\Rr}{\mathbb R}
\newcommand{\Cc}{\mathcal C}
\newcommand{\Vv}{\mathcal V}
\newcommand{\Aa}{\mathcal A}
\newcommand{\Gg}{\mathcal G}
\newcommand{\Ss}{\mathcal S}

\newcommand{\Yy}{\mathcal Y}
\newcommand{\Pp}{\mathbb P}
\newcommand{\Ee}{\mathbb E}
\newcommand{\Var}{\operatorname{Var}}

\newcommand{\tr}{\operatorname{tr}}
\newcommand{\Span}{\operatorname{span}}

\newcommand{\ind}{\mathbf 1}

\newcommand{\q}{\mathrm Q}
\newcommand{\aA}{\mathrm A}
\newcommand{\Id}{I}

\title{Quantum Potential Outcomes: Identification and Inference}

\author{
Guoyu Zhang$^{1}$ \qquad Zhenhua Lin$^{2}$ \qquad Fang Yao$^{1}$\\[0.8em]
\small $^{1}$Department of Probability and Statistics, School of Mathematical Sciences,\\
\small Center for Statistical Science, Peking University, Beijing 100871, China.\\
\small \href{mailto:guoyz@stu.pku.edu.cn}{guoyz@stu.pku.edu.cn},
\href{mailto:fyao@math.pku.edu.cn}{fyao@math.pku.edu.cn} \\[0.5em]
\small $^{2}$Department of Statistics and Data Science, National University of Singapore.\\
\small \href{mailto:linz@nus.edu.sg}{linz@nus.edu.sg}
}

\date{}

\hypersetup{
  pdftitle={Quantum Potential Outcomes: Identification and Inference},
  pdfauthor={Guoyu Zhang, Zhenhua Lin, Fang Yao}
}

\begin{document}
\maketitle

\begin{abstract}
Bell's theorem exposes a fundamental challenge at the interface
of quantum mechanics and statistical causal inference.
Within Neyman's counterfactual framework, locality, randomized measurement
settings and simultaneous local potential outcomes across alternative
measurements together imply Bell's inequality, which quantum experiments
violate.
The difficulty stems from assuming a joint local representation of outcomes
under incompatible measurements.
How to formulate potential outcomes and randomization-based inference under
the Born rule therefore remains an open question.
We address this challenge by developing a quantum potential-outcome framework
in which each unit has a fixed potential quantum state under each treatment,
and each treatment--measurement pair induces a classical response
distribution through the Born rule.
This formulation accommodates Bell inequality violations without simultaneous
local outcomes while linking distinct measurements through a common quantum
state.
We establish necessary and sufficient conditions for uniform point
identification even when the target observable is unmeasured, characterize
boundary identification from quantum-state constraints and derive sharp
partial-identification bounds.
Extending Neyman's design-based approach to account for both assignment and
quantum-measurement randomness, we provide a statistical foundation for
causal inference in randomized quantum experiments.
\end{abstract}


% Supplementary-material references use the verified section/theorem numbers
% in the original separate supplement, which is not included in this project.

\section{Introduction}
\label{sec:intro}

Bell's theorem \citep{Bell1964} exposes a foundational limit not only on
local classical physics, but also on statistical causal inference.
\citet{Gill2014} and \citet{RobinsVanderWeeleGill2015} showed that within
Neyman's counterfactual framework, locality, randomized measurement choices
and simultaneous local potential outcomes across alternative settings
together imply the Clauser--Horne--Shimony--Holt (CHSH) inequality
\citep{CHSH1969}.
Yet quantum mechanics predicts violations of this bound, and loophole-free
experiments have confirmed them \citep{HensenEtAl2015}.
\citet{WangZhang2025} further showed that joint exogeneity assumptions
routine in classical experiments can impose empirically false restrictions
in quantum settings.
The difficulty is not that randomization or statistical causal reasoning
fails, but that the classical representation of simultaneously defined local
potential outcomes can break down when alternative assignments involve
incompatible quantum measurements.
This leaves a central question unresolved: how should potential outcomes,
treatment effects and design-based inference be formulated when treatments
act on quantum systems and observed responses follow the Born rule?
The problem is further complicated when the measurement defining the target
observable is not performed in the experiment.

To see concretely how this obstruction arises, consider a source that emits
pairs of entangled particles toward two distant laboratories.
In each laboratory, an experimenter chooses one of two measurement settings,
such as the axis along which a particle's spin is measured, and records a
binary outcome.
For each pair of particles, the classical formulation specifies four local
potential outcomes, one for each of the two settings in each laboratory.
Locality requires each laboratory's potential outcome to depend only on its
own measurement setting, and measurement independence requires the settings
to be chosen independently of the potential outcomes.
Under these two assumptions, the four counterfactuals admit a joint
distribution whose bivariate marginals match the observable outcome
distributions under the four setting pairs.
\citet{Fine1982} showed that such a joint distribution exists if and only if
the correlations admit a local hidden-variable model \citep{Bell1976}, which
in turn entails the CHSH inequalities (Section~A
of the Supplementary Material elaborates on these connections).
Allowing each local outcome to depend on the distant laboratory's setting
can accommodate Bell violations classically, but it introduces
counterfactual action at a distance even though the marginal distributions
obey no-signalling.
More generally, \citet{WoodSpekkens2015}, \citet{Cavalcanti2018} and
\citet{PearlCavalcanti2021} established that classical causal models
reproducing no-signalling Bell violations require fine-tuning.
In such models, observed conditional independences hold only for particular values of the model parameters.

A different approach is to specify a potential response distribution
for each treatment--measurement combination without requiring a joint
distribution of all potential outcomes. This accommodates Bell--CHSH violations, but does not specify
how the response distributions under different measurements of the
same system are related. Quantum mechanics provides a natural way
to link these distributions: under a given treatment, they are all
determined by a common quantum state through the Born rule.
This representation not only accommodates Bell violations and
respects no-signalling for local measurements, but also provides
information to help identify or bound the expected response
under a measurement not performed in the experiment.

The idea of representing causation directly in terms of quantum
states and processes is central to quantum causal models, which
 extend
notions of common causes, graphical separation and interventions to the quantum setting
\citep{CostaShrapnel2016,AllenEtAl2017,BarrettLorenzOreshkov2019}.
\citet{WolfeEtAl2021} developed quantum inflation to test whether
observed correlations are compatible with a given quantum causal network.
Related work addresses causal discovery through tomography
\citep{RiedEtAl2015}, quantum counterfactual reasoning
\citep{SureshFrembsCavalcanti2023} and identification of quantum
processes associated with hypothetical interventions from restricted
measurements \citep{FriendKissinger2024,BarrettFriendKissinger2025}. \citet{ChavesEtAl2018} show that
quantum common causes can invalidate classical instrumental
restrictions. \citet{GachechiladzeEtAl2020} and \citet{AgrestiEtAl2022} study bounds on causal
influence measured by the largest change in outcome probabilities
under interventions. Together, these studies characterize quantum causal relations
and quantify causal influence, including through changes in
quantum output states
\citep{HutterEtAl2023,ChiribellaGoswami2025}.
However, they leave a central causal problem unresolved:
how to define, identify and estimate the effects of quantum
treatments on a prespecified measurable response.
Such an analysis must connect the quantum state under each
treatment to the response being compared across treatments
and determine whether the measurements actually performed
identify that comparison. These requirements become especially
important under incomplete measurements, where randomization
alone may leave the target treatment effect undetermined.

To compare the expected value of a prespecified observable across
treatments, we develop a quantum potential-outcome framework that retains
Neyman's finite-population approach while accommodating Bell violations.
The framework requires neither a full quantum structural causal model nor a
classical joint distribution of outcomes under incompatible measurements.
In Neyman's framework, each unit has a fixed potential outcome
under every treatment, and randomness arises from treatment assignment
\citep{Neyman1990,Rubin1974,Holland1986,ImbensRubin2015}.
In our quantum extension, the potential quantum state $\rho_i(s)$ of unit $i$
under treatment $s$ is fixed across repeated randomizations.
Treatment $s$ determines the state, whereas measurement $r$ determines how
information about that state is obtained. Each experimental arm is
therefore a treatment--measurement pair $(s,r)$, with a potential
response $Y_i(s,r)$ whose distribution is determined by the Born rule.
\textit{To our knowledge, we provide the first
potential-outcome framework for the identification and estimation
of treatment effects in randomized quantum experiments.}
The framework has three distinguishing features.

\begin{enumerate}

\item \textit{Accommodating Bell--CHSH violations.}
A classical representation with simultaneous local potential outcomes
under alternative measurement settings implies the CHSH inequality
under measurement independence, ruling out correlations observed
in quantum experiments. Our framework instead specifies a
potential-response distribution for each treatment--measurement
pair, supporting causal comparisons without imposing a joint
distribution across incompatible settings. It thus accommodates
Bell--CHSH violations
(Section~\ref{sec:qpo-bell}).

\item \textit{Physical constraints across measurement settings.}
For each unit and treatment, the response distributions
under different measurements arise from the same quantum
state through the Born rule.
The requirement that this state be positive semidefinite
with unit trace imposes physical constraints on these
distributions. These constraints connect the responses
under different measurements and allow observed outcomes
to identify or bound responses under measurements not
performed in the experiment
(Section~\ref{sec:qpo-estimands}).

\item \textit{Causal identification under quantum measurement limits.}
In a classical randomized experiment, the response of interest
is ordinarily recorded under the assigned treatment.
In a quantum experiment, however, the available measurements may
reveal only part of the information needed to determine
that response.
Even with randomized assignment and known outcome
distributions for every observed arm, the effect on a
prespecified observable may remain unidentified.
This uncertainty arises from incomplete quantum measurements
and persists even with unlimited data. The proposed framework allows us to  establish identification criteria and sharp identified
sets that determine what these measurements can reveal
about the target effect (Section~\ref{sec:id}).

\end{enumerate}

Beyond the quantum potential-outcome framework, we make two
further contributions. First, we develop identification theory
for treatment effects under incomplete quantum measurements,
establishing conditions for point identification and deriving
sharp identified sets when point identification fails.
Second, under complete randomization, we develop unbiased
estimators and derive an exact finite-population variance
decomposition accounting for treatment assignment and quantum
measurement randomness.
We show that the usual Neyman variance estimator remains
conservative and construct simultaneous confidence sets for partially
identified treatment effects.

The remainder of the paper is organized as follows.  Section~\ref{sec:prelim} reviews the classical finite-population framework and the quantum background.  Section~\ref{sec:qpo} develops the quantum potential-outcome formulation and  Section~\ref{sec:id} studies point and partial
identification under incomplete measurement designs.  Section~\ref{sec:est} provides design-based estimation and inference, including confidence sets for partially identified targets.  Section~\ref{sec:numerical} reports numerical experiments, and Section~\ref{sec:discussion} concludes.  Section~A of the Supplementary Material provides further background on Bell's theorem and the CHSH inequality.  Proofs are given in Sections~A--C, and additional numerical results are reported in Section~D.

\section{Preliminaries}
\label{sec:prelim}

We first recall the finite-population potential-outcome formulation under complete randomization and introduce the corresponding design-based notation. We then summarize the quantum formalism used in the paper. For further background on quantum mechanics, measurement compatibility and quantum-state estimation, see Section~A of the Supplementary Material as well as \citet{BarndorffGillJupp2003}, \citet{ArtilesGillGuta2005}, \citet{CaiEtAl2016}, \citet{WangLiu2022} and \citet{LahiryNussbaum2024}.

\subsection{Finite-population randomized experiments}
\label{sec:prelim-classical}

Consider a finite population of $n$ units and a finite set of treatment arms $\Gg=\{1,\ldots,K\}$.  In the classical formulation, unit $i$ has a fixed potential outcome $Y_i(g)$ under each $g\in\Gg$, and the entire collection $\{Y_i(g):i=1,\ldots,n,\ g\in\Gg\}$ is held fixed under repeated randomization.  Write $\bar Y(g)=n^{-1}\sum_iY_i(g)$ for the finite-population mean in arm $g$.  For a fixed coefficient vector $c=(c_1,\ldots,c_K)^\top$, usually satisfying $\sum_gc_g=0$ for a treatment contrast, define
\begin{align*}
\tau(c)=\sum_{g=1}^Kc_g\bar Y(g)=\frac{1}{n}\sum_{i=1}^n\sum_{g=1}^Kc_gY_i(g).
\end{align*}
Under complete randomization, exactly $n_g$ units are assigned to arm $g$, with $\sum_gn_g=n$, and the assignment is uniform over all allocations with these arm sizes. Let $Z_i(g)$ indicate whether unit $i$ is assigned to treatment arm $g$, and let $Y_i$ denote its observed response. Then
\begin{align*}
\Pp_\aA\{Z_i(g)=1\}=\frac{n_g}{n},\qquad
\widehat{\bar Y}(g)=\frac1{n_g}\sum_{i=1}^n Z_i(g)Y_i.
\end{align*}
Here $\Pp_\aA$ denotes the probability with respect to randomization.  SUTVA (stable unit treatment value assumption) requires well-defined treatment versions and no interference across units, while consistency requires $Y_i$ to equal $Y_i(g)$ when unit $i$ is assigned to arm $g$.  Under these conditions and complete randomization, $\widehat{\bar Y}(g)$ is unbiased for $\bar Y(g)$.

For the contrast estimator $\widehat{\tau}(c)=\sum_{g=1}^K c_g\widehat{\bar Y}(g)$, the randomization variance describes the variation of $\widehat{\tau}(c)$ over repeated treatment assignments while the finite population and all potential outcomes are held fixed.  Let $S_g^2=(n-1)^{-1}\sum_{i=1}^n\{Y_i(g)-\bar Y(g)\}^2$ denote the finite-population variance under arm $g$.  Also let $\tau_i(c)=\sum_{g=1}^K c_gY_i(g)$ and let $S_\tau^2(c)=(n-1)^{-1}\sum_{i=1}^n\{\tau_i(c)-\tau(c)\}^2$ denote the finite-population variance of the unit-level contrasts.  Under complete randomization,
\begin{align}
\Var_{\aA}\{\widehat{\tau}(c)\}
=
\sum_{g=1}^K\frac{c_g^2}{n_g}S_g^2
-
\frac{S_\tau^2(c)}{n}.
\label{eq:classical-neyman-var}
\end{align}
The first term reflects variation of the fixed potential outcomes across units within the treatment arms.  The second reflects heterogeneity in the unit-level treatment contrasts and is generally not identifiable because each unit is observed under only one arm.  Omitting this negative term gives the usual conservative Neyman variance estimator; see \citet{DingDasgupta2016} and \citet{LiDing2017}.  Section~\ref{sec:est} derives the corresponding variance when the observed response remains random after assignment.

\subsection{Quantum states and measurements}

In a quantum experiment, the distribution of measurement outcomes is
determined by two elements: the quantum state describing the system before
measurement, and the measurement specifying how information about the system
is obtained. Let $\Hh_d$ denote the real vector space of $d\times d$
Hermitian matrices. A quantum state is represented by a \emph{density
matrix} $\rho\in\Hh_d$ satisfying $\rho\succeq0$ and $\tr(\rho)=1$, where
$\rho\succeq0$ means that $u^\dagger\rho u\ge0$ for every $u\in\mathbb C^d$,
$\dagger$ denotes conjugate transpose and $\tr(\rho)$ is the sum of the
diagonal entries. Equivalently, the eigenvalues of $\rho$ are nonnegative
and sum to one, paralleling the normalization of a probability vector. The
set of admissible states is
$\Dd_d=\{\rho\in\Hh_d:\rho\succeq0,\ \tr(\rho)=1\}$.

A density matrix of rank one represents a \emph{pure state}, written as
$\rho=\psi\psi^\dagger$ for a unit vector $\psi\in\mathbb C^d$ with
$\psi^\dagger\psi=1$. Following standard quantum notation, we write
$|\psi\rangle$ for the column vector $\psi$ and $\langle\psi|$ for its
conjugate transpose, so that $\rho=|\psi\rangle\langle\psi|$. Density
matrices of higher rank represent \emph{mixed states}. By the spectral
decomposition, any density matrix can be written as
$\rho=\sum_{k=1}^d w_k|\psi_k\rangle\langle\psi_k|$ for orthonormal vectors
$\psi_k$ and weights $w_k\ge0$ summing to one. This admits a natural mixture
interpretation: if a system is prepared in the pure state
$|\psi_k\rangle\langle\psi_k|$ with probability $w_k$ without our knowing
which state was drawn, the resulting state is described by $\rho$. Even when
the state is pure, however, measurement outcomes can still be random.

\begin{example}[Qubit] \label{ex:qubit}
A qubit is a two-dimensional quantum system. For example, let $|0\rangle=(1,0)^\top$ and $|1\rangle=(0,1)^\top$. Together with the
identity matrix $\Id$, the three Pauli matrices
\begin{align*}
\sigma_x&=\begin{pmatrix}0&1\\1&0\end{pmatrix},&
\sigma_y&=\begin{pmatrix}0&-i\\i&0\end{pmatrix},&
\sigma_z&=\begin{pmatrix}1&0\\0&-1\end{pmatrix}
\end{align*}
form a basis of $\Hh_2$. Because a density matrix is positive semidefinite
with unit trace, every qubit state admits the \emph{Bloch representation}
\begin{align}
\rho=\frac12\{\Id+x\sigma_x+y\sigma_y+z\sigma_z\},
\qquad x^2+y^2+z^2\le1,
\label{eq:bloch}
\end{align}
where $(x,y,z)$ is called the \emph{Bloch vector}. The eigenvalues of $\rho$
are $(1\pm\sqrt{x^2+y^2+z^2})/2$, so the inequality in \eqref{eq:bloch} is
precisely the condition $\rho\succeq0$, restricting admissible Bloch vectors
to the unit \emph{Bloch ball} in $\Rr^3$. On its surface, where
$x^2+y^2+z^2=1$, $\rho$ has rank one and represents a pure state, whereas in
the interior it has rank two and represents a mixed state.
\end{example}

For a finite set of possible outcomes $\Yy$, a quantum measurement is
represented by a positive operator-valued measure (POVM), a collection
$M=\{M_y:y\in\Yy\}\subset\Hh_d$ of POVM elements satisfying $M_y\succeq0$
and $\sum_{y\in\Yy}M_y=\Id$. Given state $\rho$ and measurement $M$, the
Born rule specifies the distribution of the observed outcome $Y\in\Yy$ as
$\Pp_\q(Y=y\mid\rho,M)=\tr(M_y\rho)$ for $y\in\Yy$, where $\Pp_\q$ denotes
probability with respect to quantum-measurement randomness. Positivity of
$\rho$ and $M_y$ ensures nonnegative probabilities, and their normalizations
imply $\sum_y\tr(M_y\rho)=\tr(\rho)=1$, so each fixed measurement induces
an ordinary categorical distribution on $\Yy$. An important special case is
a \emph{projective measurement}, in which the POVM elements are orthogonal
projections satisfying $P_y^2=P_y=P_y^\dagger$, $P_yP_{y'}=0$ for $y\ne y'$
and $\sum_yP_y=\Id$. For an orthonormal basis $e_1,\ldots,e_d$, the
projectors $P_j=e_je_j^\dagger$ yield outcome probabilities
$\tr(P_j\rho)=\rho_{jj}$, which reduce to $|e_j^\dagger\psi|^2$ for a pure
state $\rho=|\psi\rangle\langle\psi|$. The complex coordinates
$e_j^\dagger\psi$ are called \emph{probability amplitudes}: their squared
magnitudes determine the probabilities in this basis, while their relative
phases can affect outcome probabilities under other measurements.

When the outcome is numerical, with $Y\in\Yy\subset\Rr$, the Born rule gives
the expectation under measurement $M$ as
$\Ee_\q(Y\mid\rho,M)=\sum_{y\in\Yy}y\tr(M_y\rho)=\tr(A_M\rho)$, where
$A_M=\sum_{y\in\Yy}yM_y$ is the first-moment operator of $M$. Thus, although
the full collection $\{M_y\}$ is needed to specify the outcome distribution,
a single Hermitian matrix $A_M$ suffices to determine its mean. More
generally, a Hermitian matrix $F\in\Hh_d$ representing a numerical quantity
of interest is called an \emph{observable}. Writing its spectral
decomposition as $F=\sum_j f_jP_j$, where $f_j$ are its distinct eigenvalues
and $P_j$ are the corresponding orthogonal spectral projectors, we have
$\sum_jP_j=\Id$, so $\{P_j\}$ defines a valid projective measurement.
Recording $f_j$ whenever outcome $j$ occurs yields a numerical response $Y$
with distribution and expectation given by
\begin{align*}
\Pp_\q(Y=f_j\mid\rho,F)=\tr(P_j\rho),\qquad
\Ee_\q(Y\mid\rho,F)=\sum_j f_j\tr(P_j\rho)=\tr(F\rho).
\end{align*} Every observable
can thus be associated with a numerical measurement whose mean is a linear
functional of the quantum state. This representation is particularly useful
for defining statistical targets: taking $F=M_y$ recovers the probability of
outcome $y$ under $M$, and taking $F=A_M$ recovers its mean. More generally,
specifying a target observable $F$ defines the quantity of interest through
$\tr(F\rho)$ regardless of whether the measurement associated with $F$ is
performed in the experiment, providing the basis for our causal estimands in
Section~\ref{sec:qpo-estimands}.

\begin{example}[Qubit measurements and observables]\label{ex:qubit-measurements}
For the qubit in Example~\ref{ex:qubit}, consider the projective $Z$ and $X$
measurements associated with the observables $\sigma_z$ and $\sigma_x$. Both
have eigenvalues $\pm1$, with spectral projectors $(\Id\pm\sigma_z)/2$ and
$(\Id\pm\sigma_x)/2$, respectively. Denoting the corresponding $\pm1$
outcomes by $Y_Z$ and $Y_X$, the Born rule yields
$\Pp_\q(Y_Z=\pm1\mid\rho)=(1\pm z)/2$ and
$\Pp_\q(Y_X=\pm1\mid\rho)=(1\pm x)/2$, so that $\Ee_\q(Y_Z\mid\rho)=z$ and
$\Ee_\q(Y_X\mid\rho)=x$. Similarly, the projective $Y$ measurement
associated with $\sigma_y$ produces a numerical outcome with expectation
$y$. The three Bloch coordinates $(x,y,z)$ thus admit a direct statistical
interpretation as the mean responses under three measurement settings. More
generally, for any unit vector $a=(a_x,a_y,a_z)\in\Rr^3$, the observable
$F_a=a_x\sigma_x+a_y\sigma_y+a_z\sigma_z$ has eigenvalues $\pm1$ and
spectral projectors $(\Id\pm F_a)/2$. Writing $Y_a$ for its numerical
outcome, we obtain
$\Pp_\q(Y_a=\pm1\mid\rho)=\{1\pm(a_xx+a_yy+a_zz)\}/2$ and
$\Ee_\q(Y_a\mid\rho)=\tr(F_a\rho)=a_xx+a_yy+a_zz$. The same quantum state
therefore determines a family of outcome distributions indexed by the
measurement direction.
\end{example}

\section{Quantum potential outcomes in randomized experiments}
\label{sec:qpo}

\subsection{Potential-outcome formulation}
\label{sec:qpo-estimands}

Let $i=1,\ldots,n$ index a fixed population of experimental units,
and let $\Ss$ be a finite set of treatments. For each $s\in\Ss$,
the potential quantum state $\rho_i(s)\in\Dd_d$ describes unit $i$
immediately before the final measurement if treatment $s$ were
applied. The collection $\{\rho_i(s):i=1,\ldots,n,\ s\in\Ss\}$
is fixed across repeated experiments, and the states may differ
between units and treatments. 

Let $\mathcal R$ be a finite set of measurement settings. Each
$r\in\mathcal R$ specifies a known POVM
$M^r=\{M_y^r:y\in\Yy_r\}$, where $\Yy_r$ is the set of possible
classical outcomes. For treatment $s$ and measurement setting $r$,
the potential outcome $Y_i(s,r)$ has the Born distribution
\begin{align}
\Pp_\q\{Y_i(s,r)=y\}
=\tr\{M_y^r\rho_i(s)\},
\qquad y\in\Yy_r.
\label{eq:potential-law}
\end{align}
The treatment determines the state entering the final measurement,
and the measurement determines what is recorded as the outcome.
Consequently, both $s$ and $r$ enter the potential outcome.
For a fixed unit and treatment, changing $r$ can change the
outcome space and the outcome probabilities.
The potential states $\rho_i(s)$ and the distributions in
\eqref{eq:potential-law} are fixed quantities.
Randomness enters from two separate sources: the random assignment of units
and the random realization of the measurement outcome.

The formulation does not impose simultaneous local potential outcomes
that suffer from the cross-setting restrictions in the Bell--CHSH
model (see Section~\ref{sec:qpo-bell}). Moreover, 
the distributions in \eqref{eq:potential-law} are specified
separately for different measurement settings and no joint
distribution of potential outcomes across incompatible settings
is imposed. In quantum physics, it is not always possible to perform several measurements jointly so that, for every input state, each measurement's outcome distribution is recovered as a marginal of the joint distribution. Measurements for which no such joint measurement exists are called
\emph{incompatible}.
For example, the projective $X$ and $Z$ measurements of a qubit are
incompatible \citep{GuhneEtAl2023}; see Supplementary
Section~A.1 for details.

Let $F\in\Hh_d$ be the Hermitian observable specifying the numerical
response of interest.
Suppose $F=\sum_k f_kP_k$ is its spectral decomposition, where
$f_k$ are the distinct eigenvalues and $P_k$ are the
corresponding spectral projectors. We define $Y_i^F(s)$
as the numerical outcome that would be obtained by applying
treatment $s$ to unit $i$ and then performing the projective
measurement $\{P_k\}_k$ associated with $F$, with eigenvalue $f_k$
recorded whenever outcome $k$ occurs. By the Born rule,
its distribution is given by 
\[
\Pp_\q\{Y_i^F(s)=f_k\}=\tr\{P_k\rho_i(s)\}.
\]
If an available measurement setting $r$ implements this
projective measurement  with the eigenvalues of $F$ as its
numerical outcomes, then $Y_i^F(s)$ coincides with $Y_i(s,r)$
in \eqref{eq:potential-law}. More generally, note that the target
response $Y_i^F(s)$ is well defined through the potential
state $\rho_i(s)$, regardless of whether the associated
measurement is included in the experiment.

\begin{remark}\label{rem:F}
Consider two procedures for preparing pairs of qubits.
Their mean fidelities with a target Bell state measure how
closely the prepared states match the target. When the qubits
are in separate laboratories, the corresponding observable
$F$ may be difficult to measure directly. As shown in
Supplementary Section~A.7,
local measurements along three axes identify both means,
and measurements along two of these axes can still yield
informative bounds. The problem of learning causal quantities from
restricted measurements arises more broadly in quantum causal
inference, such as identifying interventional quantum
processes \citep{FriendKissinger2024,BarrettFriendKissinger2025}
and estimating causal influence
\citep{ChiribellaGoswami2025}. In our setting, it is therefore
important to distinguish the target observable, which defines
the quantity of scientific interest, from the measurements
actually performed, which determine the information available
for estimating it.
\end{remark}

Let $\bar\rho_n(s)=n^{-1}\sum_{i=1}^n\rho_i(s)$ denote the
average potential state. The population mean response is
\begin{align*}
\theta_F(s)
=\frac1n\sum_{i=1}^n\Ee_\q\{Y_i^F(s)\}
=\tr\{F\bar\rho_n(s)\}.
\end{align*}
For two distinct treatments $s,s'\in\Ss$, define the average
treatment effect (ATE) by
\begin{align*}
\Delta_F(s,s')
&=\theta_F(s)-\theta_F(s') \\
&=\frac{1}{n}\sum_{i=1}^n \left[\Ee_\q\{Y_i^F(s)\} - \Ee_\q\{Y_i^F(s')\}\right]
=\tr\bigl[F\{\bar\rho_n(s)-\bar\rho_n(s')\}\bigr].
\end{align*}
For each unit, the contrast
$\Ee_\q\{Y_i^F(s)\}-\Ee_\q\{Y_i^F(s')\}$ compares the expected
responses to the same observable under the two treatments.
This contrast is fixed even though the potential responses are random. The ATE averages these
contrasts over the population and is defined without
requiring a joint distribution of the potential responses.

\subsection{Assignment and identification}
\label{sec:qpo-assignment}
As discussed in Remark~\ref{rem:F}, the measurement associated with $F$ need not be performed in the experiment. The identification problem is whether the available measurement outcome distributions determine the ATE for this response and, if not, what bounds they imply.

Let $\Gg\subseteq\Ss\times\mathcal R$ be the set of experimental
arms, and let $\mathcal R_s=\{r:(s,r)\in\Gg\}$ denote the
measurements included under treatment $s$. Write $G_i=(S_i,R_i)$
for the arm assigned to unit $i$, $G=(G_1,\ldots,G_n)$ for the
allocation vector and $Z_i(g)=\ind\{G_i=g\}$ for the assignment
indicator. Let $Y_i$ denote the observed outcome. We use
$\Pp_{\aA,\q}$ and $\Ee_{\aA,\q}$ for probability and expectation
over assignment and measurement randomness. %Statements involving
%$G$ and a potential outcome are interpreted separately for each
%fixed $i,s,r$. They do not require a joint law for all potential
%outcomes across measurement settings.

\begin{assumption}[SUTVA]
\label{ass:sutva}
For every unit $i$ and treatment $s$, the potential state
$\rho_i(s)$ is well defined and depends only on unit $i$'s
own treatment. Each measurement setting $r$ implements the
specified POVM $M^r$. Treatments and measurements assigned
to other units do not alter unit $i$'s state or the marginal
distribution of its final measurement outcome.
\end{assumption}

As in the classical framework, SUTVA requires well-defined
treatments and excludes interference across units
\citep{Rubin1974,ImbensRubin2015}. In our framework, measurement settings must also be
well-defined. The treatment label should distinguish
procedures that produce different potential states, and the
measurement label should distinguish procedures that correspond
to different POVMs. Otherwise, the same pair $(s,r)$ would
not specify a unique potential outcome distribution. The requirement of 
no interference  means that changing another
unit's assignment leaves unit $i$'s state and outcome law
unchanged. 

\begin{assumption}[Quantum consistency]
\label{ass:consistency}
For every allocation $\gamma$ with
$\Pp_\aA(G=\gamma)>0$ and $\gamma_i=(s,r)$,
\begin{align*}
\Pp_{\aA,\q}(Y_i=y\mid G=\gamma)
=\Pp_{\aA,\q}\{Y_i(s,r)=y\mid G=\gamma\},
\qquad y\in\Yy_r.
\end{align*}
\end{assumption}

In the classical finite-population framework, potential
outcomes are fixed numerical values, so assignment determines
which value is observed. Classical consistency requires
$Y_i=Y_i(s,r)$ when $G_i=(s,r)$
\citep{ImbensRubin2015}.
In contrast, in our quantum formulation, the observed response can remain random even when the assigned treatment and measurement setting are fixed, owing to the intrinsic randomness of quantum measurement. The potential state determines
the probability distribution of the response. Accordingly, quantum consistency is formulated
as an equality of this distribution with the conditional distribution of the observed response.

\begin{assumption}[Randomized assignment]
\label{ass:randomization}
The allocation vector $G$ is generated from a known
randomization distribution $\Pp_\aA$. For every unit $i$
and arm $(s,r)\in\Gg$, $G$ is independent of $Y_i(s,r)$.
\end{assumption}

Randomization requires that conditioning on the allocation
leave the marginal distribution of each potential response
unchanged \citep{Neyman1990,ImbensRubin2015}. 
The condition concerns the entire vector $G$, so it also
applies when later calculations condition on the assignments
of all units. It does not require independence among assignments to different
units. Complete randomization, for example,
has dependent assignments because the arm sizes are fixed.
%Together, consistency and randomization establish the link
%between the observed data and the potential states:
%consistency ensures that the observed outcome follows the
%distribution of the potential response corresponding to the
%received assignment, while randomization ensures that this
%distribution is unaffected by conditioning on the allocation
%and is therefore given by the Born rule.

\begin{assumption}[Positivity]
\label{ass:positivity}
For every unit $i$ and arm $g\in\Gg$, the assignment
probability $\pi_i(g)=\Pp_\aA(G_i=g)$ is positive.
\end{assumption}

The positivity requirement applies to the arms
in $\Gg$, not to all possible measurements. Under complete
randomization, it reduces to a positive size for every 
arm. 
For any allocation $\gamma$ with positive assignment probability
and $\gamma_i=(s,r)$, the assumptions imply
\begin{align*}
\Pp_{\aA,\q}(Y_i=y\mid G=\gamma)
=\Pp_{\aA,\q}\{Y_i(s,r)=y\mid G=\gamma\}
=\tr\{M_y^r\rho_i(s)\},
\end{align*}
for all $y\in\Yy_r$.
Here the first equality follows from quantum consistency and the
second from randomized assignment and \eqref{eq:potential-law}.
%Averaging over the other units' assignments gives the same Born distribution conditional on $G_i=(s,r)$.

Under the above assumptions, if the expectation of the target observable
$F$ can be calculated directly from the outcome distribution
of an available measurement, then its treatment mean
$\theta_F(s)$ is identified. This includes, for example,
the case where the scientific quantity of interest is the
probability of a particular measurement outcome or the mean
of a directly measured numerical response. If the relevant
measurement is performed under both treatments, the ATE
is then identified by the difference between the corresponding
treatment means.  Section~\ref{sec:id} studies
point identification of $\Delta_F(s,s')$ and derives sharp
bounds when  the target observable does not align with the available measurements.

\subsection{Bell--CHSH and simultaneous potential outcomes}
\label{sec:qpo-bell}

We return to the Bell--CHSH restriction that motivated the
proposed framework. We first show that the existence of simultaneous
local potential outcomes implies the CHSH inequality. 
In the Bell--CHSH setting, two observers at separate locations
each measure one component of a bipartite system. We refer to
these observers as Alice and Bob and treat the entire pair
of components as one experimental unit. Fix treatment $s$.
For unit $i$, let $X_i\in\{0,1\}$ and $Z_i\in\{0,1\}$
denote the randomized choices between two measurement settings
at Alice's and Bob's locations, respectively, and let
$A_i,B_i\in\{-1,+1\}$ denote the corresponding observed outcomes.
In a classical potential-outcome formulation, suppose that the four
outcomes $A_i(s,0),A_i(s,1),B_i(s,0),B_i(s,1)$ are simultaneously defined
for every unit and satisfy locality.
That is, Alice's potential outcome depends on her own setting $x$ but not
on Bob's setting $z$, and Bob's depends on $z$ but not on $x$. Because the settings are
randomized, these fixed potential outcomes are independent
of the setting assignments under the randomization distribution.
Define
\begin{align*}
C^{\mathrm{cl}}_{xz,n}(s)
&=\frac1n\sum_{i=1}^n A_i(s,x)B_i(s,z),\\
S^{\mathrm{cl}}_{\mathrm{CHSH},n}(s)
&=C^{\mathrm{cl}}_{00,n}(s)+C^{\mathrm{cl}}_{01,n}(s)
+C^{\mathrm{cl}}_{10,n}(s)-C^{\mathrm{cl}}_{11,n}(s).
\end{align*}

\begin{proposition}[CHSH bound under simultaneous potential outcomes and locality]
\label{prop:chsh-classical}
If $A_i(s,0),\allowbreak A_i(s,1),\allowbreak B_i(s,0),\allowbreak B_i(s,1)\in\{-1,+1\}$ are simultaneously defined for every unit and satisfy the locality condition above, then
\begin{align}
\left|S^{\mathrm{cl}}_{\mathrm{CHSH},n}(s)\right|\le2.
\label{eq:chsh-classical}
\end{align}
\end{proposition}

Although the four local potential outcomes are not
jointly observed, randomization allows us to identify each
correlation $C^{\mathrm{cl}}_{xz,n}(s)$ from the corresponding
experimental arm. The bound in \eqref{eq:chsh-classical} follows from the assumption that the local potential outcomes are simultaneously defined and satisfy locality.
Proposition~\ref{prop:chsh-classical} thus provides an empirically testable implication
of this additional assumption, corresponding to the Bell--CHSH restriction
 and Fine's
joint-distribution characterization \citep{Fine1982}.

We next show how our quantum formulation accommodates
the violations of the CHSH inequality observed in
quantum experiments. 
Consider the same experiment as above, and let $\rho_{AB,i}(s)$ denote the bipartite
potential state of unit $i$ under treatment $s$, immediately
before measurement. When unit $i$ receives treatment $s$
and measurement settings $(x,z)$, the joint distribution
of its two local outcomes is given by the Born rule:
\begin{align}
\Pp_\q\{A_i=a,B_i=b\mid S_i=s,X_i=x,Z_i=z\}
=\tr\{(M_a^x\otimes N_b^z)\rho_{AB,i}(s)\}.
\label{eq:bell-context-law}
\end{align}
Here $M_a^x$ and $N_b^z$ are the local POVM elements for outcomes
$a$ and $b$ at settings $x$ and $z$, respectively.
The symbol $\otimes$ denotes the tensor product of operators,
represented by the usual Kronecker product of their matrices. 
The same potential state $\rho_{AB,i}(s)$ determines the
joint distribution of the two local outcomes for each
of the four setting pairs, without requiring a joint
distribution of all four local potential outcomes across
alternative settings.

To see how these quantum distributions can break the
Bell--CHSH restriction, suppose that every unit under treatment
$s$ is in the Bell state
$|\Phi^+\rangle=(|00\rangle+|11\rangle)/\sqrt2$,
where $|jk\rangle=|j\rangle\otimes|k\rangle$ for $j,k\in\{0,1\}$.
Consider the local observables $A_0=\sigma_z$,
$A_1=\sigma_x$, $B_0=(\sigma_z+\sigma_x)/\sqrt2$
and $B_1=(\sigma_z-\sigma_x)/\sqrt2$.
The Born rule yields the four correlations
$C^\q_{00,n}(s)=C^\q_{01,n}(s)=C^\q_{10,n}(s)=1/\sqrt2$
and $C^\q_{11,n}(s)=-1/\sqrt2$. Consequently,
$S^\q_{\mathrm{CHSH},n}(s)=2\sqrt2>2$,
breaking the bound in \eqref{eq:chsh-classical}. Violations of the CHSH inequality have indeed been observed in quantum experiments \citep{HensenEtAl2015}.

This comparison shows that simultaneous local potential outcomes
impose restrictions that quantum systems can violate. Our framework
instead uses potential quantum states to specify an outcome
distribution for each treatment--measurement assignment.
We use these distributions to define treatment effects.
Our identification and inference results require
no joint distribution of a unit's potential outcomes across
measurement settings.

\section{Identification with incomplete measurements}
\label{sec:id}

Section~\ref{sec:qpo-assignment} establishes identification of the
ATE when the prespecified observable $F$ is measured under each
treatment. We now consider identification when the projective measurement associated with $F$ may not be performed. Throughout this section, we treat
the available measurement outcome probabilities as known, leaving
estimation and statistical uncertainty to subsequent sections.

\subsection{Point identification}
\label{sec:id-map}

Fix a treatment $s$ with $\mathcal R_s\ne\varnothing$. Under
Assumptions~\ref{ass:sutva}--\ref{ass:positivity}, the identified
probabilities are
\begin{align}
p_{n,y}(s,r)
&=\frac1n\sum_{i=1}^n
  \Pp_{\aA,\q}\{Y_i=y\mid G_i=(s,r)\} =\tr\{M_y^r\bar\rho_n(s)\},
\qquad r\in\mathcal R_s,\quad y\in\Yy_r.
\label{eq:observed-probabilities}
\end{align}
Let $\Vv_s=\Span_{\Rr}\{M_y^r:r\in\mathcal R_s,\ y\in\Yy_r\}$ and note that  $\Id\in\Vv_s$. Select measurement
operators $E_1,\ldots,E_m$ from the available measurements
under treatment $s$ such that $\{\Id,E_1,\ldots,E_m\}$
forms a basis of $\Vv_s$, where $m+1$ is the dimension of $\Vv_s$. Define
\begin{align*}
p_s=\Aa_s(\bar\rho_n(s)),\qquad
\Aa_s(\rho)=\bigl(\tr(E_1\rho),\ldots,\tr(E_m\rho)\bigr)^\top.
\end{align*}
Thus, $p_s$ is a vector of population-level outcome
probabilities that
determines all the available measurement outcome probabilities
under treatment $s$.

\begin{definition}[Uniform point identification]
\label{def:uniform-id}
The functional $\theta_F(s)$ is uniformly point identified by the observed measurement probabilities if, for every $\rho_1,\rho_2\in\Dd_d$,
\begin{align*}
\Aa_s(\rho_1)=\Aa_s(\rho_2)
\quad\Longrightarrow\quad
\tr(F\rho_1)=\tr(F\rho_2).
\end{align*}
\end{definition}

\begin{theorem}
\label{thm:uniform-id}
Under Assumptions~\ref{ass:sutva}--\ref{ass:positivity},
for a fixed treatment $s$ and target observable $F\in\Hh_d$,
the treatment mean $\theta_F(s)$ is uniformly point
identified if and only if
\begin{align*}
F\in\Vv_s.
\end{align*}
In this case, writing
$F=\nu\Id+\sum_{j=1}^m\lambda_jE_j$, we have $\theta_F(s)=\nu+\lambda^\top p_s$ with $\lambda=(\lambda_1,\ldots,\lambda_m)^\top$.
\end{theorem}

Theorem~\ref{thm:uniform-id} identifies the target when $F\in\Vv_s$
without requiring full state reconstruction, which requires $\Vv_s=\Hh_d$.
This parallels the row-space criterion for estimability in linear models and
informational completeness in quantum tomography
\citep{ChenEtAl2013,KalevKosutDeutsch2015,BaldwinDeutschKalev2016}.

\subsection{Partial identification and state constraints}
\label{sec:id-partial}

When $F\not\in\Vv_s$, the available measurement probabilities no longer
guarantee point identification of the target mean. Nevertheless,
these probabilities, together with the constraints on quantum
states, may still provide informative bounds on $\theta_F(s)$.

For 
$p\in\Aa_s(\Dd_d):=\{\Aa_s(\rho):\rho\in \Dd_d\}$, define $\Cc_s(p)=\{\rho\in\Dd_d:\Aa_s(\rho)=p\}$.
This is the compact and convex set of all possible average
potential states under treatment $s$ that are compatible with
the given measurement probabilities. For a target observable $F$,
the smallest and largest possible values of $\theta_F(s)$ are
\begin{align*}
L_{s,F}(p)=\min_{\rho\in\Cc_s(p)}\tr(F\rho),\quad\quad
U_{s,F}(p)=\max_{\rho\in\Cc_s(p)}\tr(F\rho).
\end{align*}

\begin{theorem}[Sharp identified set]
\label{thm:sharp-id}
Under Assumptions~\ref{ass:sutva}--\ref{ass:positivity}, for a fixed treatment $s$, target $F\in\Hh_d$ and every $p\in\Aa_s(\Dd_d)$, the sharp identified set for $\theta_F(s)$ given $p$ is
\begin{align*}
\Theta_{s,F}(p)=[L_{s,F}(p),U_{s,F}(p)].
\end{align*}
Every value in the interval is attained by a density matrix in $\Cc_s(p)$ and therefore by an admissible finite population under the framework.
\end{theorem}

Both bounds can be computed by semidefinite programming.
Supplementary Section~B.3 gives the dual
formulations.

%The sharp bounds are obtained by
%semidefinite programming, as in incomplete tomography and certification
%\citep{MacielCesarioVianna2011,KeithEtAl2018,ZambranoEtAl2024}.
%Dual representations are given in Supplementary Section~B.3.

When $F\notin\Vv_s$, uniform point identification fails, but
$\theta_F(s)$ may still be point identified at certain values
of the measurement probability vector $p$. The following proposition
characterizes this pointwise identification.

\begin{proposition}[Pointwise identification]
\label{prop:pointwise}
For a fixed treatment $s$, target $F\in\Hh_d$ and $p\in\Aa_s(\Dd_d)$, the
target mean is point identified at $p$ (so $L_{s,F}(p)=U_{s,F}(p)$) if and
only if $F$ is orthogonal to $\Span\{\Cc_s(p)-\Cc_s(p)\}$ under the trace
inner product, namely,
\begin{align*}
\tr\{F(\rho_1-\rho_2)\}=0
\qquad\text{for all }\rho_1,\rho_2\in\Cc_s(p).
\end{align*}
\end{proposition}

Thus, pointwise identification does not require the average
potential state to be uniquely determined. Instead, it only
requires that all states compatible with the given measurement
probabilities yield the same value of the target mean.
The next theorem characterizes when such identification is
possible.

\begin{theorem}
\label{thm:interior}
For a fixed treatment $s$, target $F\in\Hh_d$ and $p\in\Aa_s(\Dd_d)$, suppose that $\Cc_s(p)$ contains a positive definite state $\rho_0\succ0$. Then
\begin{align*}
L_{s,F}(p)=U_{s,F}(p)\quad\Longleftrightarrow\quad F\in\Vv_s.
\end{align*}
\end{theorem}

Theorem~\ref{thm:interior} shows that pointwise identification
beyond the span condition $F\in\Vv_s$ is possible only when every state
compatible with the given measurement probabilities lies on
the boundary of the state space, or equivalently, is rank
deficient. In such cases, the positive-semidefinite constraint
can further restrict the compatible states and may even
determine the target mean uniquely. The following qubit
example illustrates this phenomenon. Supplementary Theorem~S1 shows that the
largest possible width of the identified interval for
$\theta_F(s)$ equals twice the distance from $F$ to $\Vv_s$
in operator norm. 

\begin{example}
\label{ex:qubit-boundary}
Continuing the qubit example, suppose only the projective
$Z$ measurement, with possible outcomes $+1$ and $-1$, is
performed and identifies
$z=2p_Z(+1)-1$. The other two Bloch coordinates, $x$ and $y$,
are not directly identified but are constrained by
$x^2+y^2\le1-z^2$ in \eqref{eq:bloch}. 
Now consider the target observable $F_a=a_x\sigma_x+a_y\sigma_y+a_z\sigma_z$ for a unit
Bloch direction $a=(a_x,a_y,a_z)$. 
Suppose the quantity of interest is 
\[
p_a(+1)=\frac{1+a_xx+a_yy+a_zz}{2}=\tr\bigg(\frac{I+F_a}{2}\rho\bigg),
\]
the probability of
obtaining the outcome $+1$. 
Minimizing and maximizing this probability over the disk
$x^2+y^2\le1-z^2$ yields the sharp bounds
\begin{align*}
L_a(z)&=\tfrac12\{1+a_zz-\sqrt{1-a_z^2}\sqrt{1-z^2}\},\\
U_a(z)&=\tfrac12\{1+a_zz+\sqrt{1-a_z^2}\sqrt{1-z^2}\}.
\end{align*}

In particular, consider the special case 
$a=(1,0,0)$ so that $F_a=\sigma_x$. When $z=0$, the identified interval for
$p_a(+1)$ is $[0,1]$, so the available measurement
provides no information about this probability.
When $|z|=1$, however, the interval collapses to
$\{1/2\}$, since the state constraint forces $x=y=0$ and yields a boundary state.
Thus, although the target observable $F_a=\sigma_x$ lies outside the measured span,
the probability $p_a(+1)$ is still point identified at these boundary states.
\end{example}

This example also illustrates an inferential advantage of
representing potential responses through a common quantum
state. In a classical formulation that specifies only the potential
response distribution for each measurement setting, learning
about one distribution from another requires additional
assumptions. Moreover, as the Bell--CHSH example illustrates,
such additional assumptions must be chosen with care to ensure that the
resulting model remains compatible with experimentally observed
quantum correlations. In contrast, in our formulation, the quantum state naturally
provides a common structure linking the outcome distributions
under different measurement settings, while accommodating
violations of the Bell--CHSH inequality. The constraints on
the quantum state can therefore provide information about
responses under measurements not performed in the experiment
and may even lead to point identification.

\subsection{Identification of average treatment effects}
\label{sec:id-contrast}

Under the assumptions of Theorem~\ref{thm:uniform-id}, the ATE
$\Delta_F(s,s')$ is uniformly point identified if and only if
$F\in\Vv_s\cap\Vv_{s'}$ (see Supplementary
Section~B.8 for the proof).
When this condition holds, choose real-valued weights
$b_{a,r}(y)$ for each $a\in\{s,s'\}$ such that
\begin{align}
F=\sum_{r\in\mathcal R_a}\sum_{y\in\Yy_r}b_{a,r}(y)M_y^r.
\label{eq:target-representation}
\end{align}
By linearity of the trace and \eqref{eq:observed-probabilities},
the ATE can be expressed in terms of the expected weighted
outcomes of the available measurements:
\begin{align}
\Delta_F(s,s')
&=\frac1n\sum_i\sum_{r\in\mathcal R_s}
\Ee_{\aA,\q}\{b_{s,r}(Y_i)\mid G_i=(s,r)\}\notag\\
&\quad-\frac1n\sum_i\sum_{r\in\mathcal R_{s'}}
\Ee_{\aA,\q}\{b_{s',r}(Y_i)\mid G_i=(s',r)\}.
\label{eq:ate-observed}
\end{align}
Importantly, the measurements performed under the two
treatments need not be the same, nor do the corresponding
outcome weights. As long as the weighted measurement
operators in each treatment represent the same target
observable $F$, their expected weighted outcomes can be
used to recover the respective treatment means. This
representation also provides the basis for constructing
an unbiased estimator of the ATE in
Section~\ref{sec:est}.

When $F\notin\Vv_s$ or $F\notin\Vv_{s'}$, the ATE may still be
partially identified. Applying Theorem~\ref{thm:sharp-id} to the
measurements available under each treatment gives the following corollary.

\begin{corollary}[Sharp identified set for the ATE]
\label{cor:contrast-bounds}
Under Assumptions~\ref{ass:sutva}--\ref{ass:positivity},
let $s,s'\in\Ss$ be distinct treatments, each with at least
one measurement setting, and let $F\in\Hh_d$ be the target observable.
If no additional restrictions are imposed on the
relationship between $\bar\rho_n(s)$ and $\bar\rho_n(s')$,
then the sharp identified set for $\Delta_F(s,s')$ is
\begin{align*}
[L_{s,F}(p_s)-U_{s',F}(p_{s'}),\,U_{s,F}(p_s)-L_{s',F}(p_{s'})].
\end{align*}
\end{corollary}

Even when neither treatment mean is point identified,
the sharp interval for the ATE can exclude zero and thus
determine the sign of the effect
(Supplementary Section~A.7).

\section{Design-based estimation and inference}
\label{sec:est}

The preceding section studies identification by treating
the available measurement outcome probabilities as known.
We now turn to estimation and inference from a single
completely randomized experiment. Exactly $n_g\ge1$ units
are assigned to each experimental arm $g\in\Gg$, with
$\sum_g n_g=n$, and all allocations with these arm sizes
are equally likely. As before, the potential quantum states
and measurement operators are treated as fixed.

%Unlike in the classical finite-population framework with
%fixed potential outcomes, there are two sources of randomness
%in our setting: the random assignment of units to experimental
%arms and the randomness of the measurement outcomes given
%the assignment. Our inference procedure accounts for both.

\subsection{Estimation and inference of the identified effect}
\label{sec:est-var}
Throughout this subsection, we consider a target observable $F$ that satisfies
$F\in\Vv_s\cap\Vv_{s'}$. For each treatment, fix a set of weights satisfying
\eqref{eq:target-representation} for the given $F$ and the known
POVMs, independently of the observed outcomes. Motivated by the identification
formula \eqref{eq:ate-observed}, we estimate the treatment
mean by \begin{align*}
\widehat\theta_F(a)
=\sum_{r\in\mathcal R_a}\frac1{n_{(a,r)}}
\sum_{i:G_i=(a,r)}b_{a,r}(Y_i),
\qquad\quad a\in\{s,s'\},
\end{align*}
and estimate the ATE by
$\widehat\Delta_F(s,s')
=\widehat\theta_F(s)-\widehat\theta_F(s')$.
The estimator first calculates the average weighted outcome
within each experimental arm and then sums these averages
over the measurement settings under each treatment.
Although each unit is measured only once, observations from
different measurement settings collectively provide information
about the expectation of the same target observable $F$.

Unlike the classical finite-population framework with fixed potential
outcomes, our setting involves two sources of randomness: the random
assignment of units to experimental arms and the randomness of measurement
outcomes given the assignment.
A similar distinction between assignment and response randomness arises in
stochastic potential-outcome models \citep{RobinsGreenland1989,Yang2025}.
To characterize these two sources of variability in
$\widehat\Delta_F(s,s')$, for each arm $g=(a,r)$ under either treatment,
define
\begin{align*}
\mu_i(g)=\Ee_\q[b_{a,r}\{Y_i(a,r)\}],\quad
v_i(g)=\Var_\q[b_{a,r}\{Y_i(a,r)\}].
\end{align*}
Here $\mu_i(g)$ is the expected weighted outcome for unit
$i$ if assigned to arm $g$, and $v_i(g)$ is the variance
arising from the quantum measurement of that unit.
Both quantities are fixed and determined by the potential state and the
measurement operators.

Let $S_{\mu,g}^2$ denote the finite-population variance of
the unit-level means $\{\mu_i(g)\}_{i=1}^n$, and let
$\bar v_g=n^{-1}\sum_i v_i(g)$ denote the average measurement
variance. The former describes heterogeneity across units
in their expected responses, whereas the latter describes
the average randomness of their measurement outcomes. In addition, define the unit-level expected treatment effect
for the target observable $F$ as $\tau_{i,F}=\tr[F\{\rho_i(s)-\rho_i(s')\}]$, whose finite-population average is $\Delta_F(s,s')$.
Let $S_{\tau,F}^2$ denote the finite-population variance of
these unit-level expected treatment effects. Both
$S_{\mu,g}^2$ and $S_{\tau,F}^2$ are calculated with
denominator $n-1$. Unless otherwise specified, sums over
$g$ below include all experimental arms under treatments
$s$ and $s'$.
 To characterize
the contribution of measurement randomness to the variance
of our estimator, we impose the following assumption.

\begin{assumption}[Conditional independence of measurement outcomes]
\label{ass:unit-independence}
Conditional on the experimental-arm assignment, the observed measurement outcomes of distinct experimental units are mutually independent.
\end{assumption}

For brevity, we write $\Delta_F$ and $\widehat\Delta_F$
for $\Delta_F(s,s')$ and $\widehat\Delta_F(s,s')$,
respectively.
\begin{theorem}[Unbiased estimation and exact variance of the ATE]
\label{thm:ate-exact}
Under complete randomization and Assumptions~\ref{ass:sutva},
\ref{ass:consistency} and \ref{ass:randomization},
$\Ee_{\aA,\q}(\widehat\Delta_F)=\Delta_F$.
With Assumption~\ref{ass:unit-independence},
\begin{align}
\Var_{\aA,\q}(\widehat\Delta_F)
=\sum_g\frac{S_{\mu,g}^2+\bar v_g}{n_g}-\frac{S_{\tau,F}^2}{n}.
\label{eq:ate-exact-var}
\end{align}
For $n_g\ge2$, let $s_{b,g}^2$ be the sample variance of
$b_{a,r}(Y_i)$ within arm $g=(a,r)$. Then
$\Ee_{\aA,\q}(s_{b,g}^2)=S_{\mu,g}^2+\bar v_g$. If $n_g\ge2$ for every arm in the comparison,
\begin{align*}
\Ee_{\aA,\q}(\widehat V_F)-\Var_{\aA,\q}(\widehat\Delta_F)
=\frac{S_{\tau,F}^2}{n}\ge0,\qquad \widehat V_F&=\sum_g\frac{s_{b,g}^2}{n_g}.
\end{align*}
\end{theorem}

The variance in \eqref{eq:ate-exact-var} decomposes into
two components:
\begin{align*}
\underbrace{
\sum_g\frac{S_{\mu,g}^2}{n_g}
-\frac{S_{\tau,F}^2}{n}
}_{\text{assignment variance}}
\quad+\quad
\underbrace{
\sum_g\frac{\bar v_g}{n_g}
}_{\text{measurement variance}}.
\end{align*}
The first component arises due to assignment randomness, and the second arises because measurement outcomes
can remain random even when the allocation is fixed.
When the measurement variances vanish, the variance formula
reduces to the classical formula
\eqref{eq:classical-neyman-var}.

Although the two sources of variability are conceptually
distinct, their contributions to the within-arm variability
need not be estimated separately. The within-arm sample
variance $s_{b,g}^2$ is unbiased for their sum
$S_{\mu,g}^2+\bar v_g$. As in classical finite-population
inference, the heterogeneity of the unit-level expected
treatment effects, $S_{\tau,F}^2$, is not generally
identified. Omitting this nonnegative term from the variance
formula gives the conservative variance estimator
$\widehat V_F$.
Supplementary Section~C gives the corresponding general linear-contrast
results and their proofs.

We next establish the asymptotic distribution of the ATE
estimator.

\begin{assumption}[Asymptotic regularity for the ATE]
\label{ass:ate-asymptotic}
For a sequence of finite populations with a fixed set of arms:
\begin{enumerate}[topsep=4pt]
\item $n_g/n\to\pi_g\in(0,1)$ for every arm;
\item the finite-population covariances of the means $\mu_i(g)$
and the average measurement variances $\bar v_g$ converge to finite limits;
\item the weighted outcomes $b_{a,r}\{Y_i(a,r)\}$ are uniformly
bounded across units, relevant arms and population sizes;
\item $n\Var_{\aA,\q}(\widehat\Delta_F)\to\sigma^2>0$.
\end{enumerate}
\end{assumption}

\begin{theorem}[Asymptotic normality of the ATE estimator]
\label{thm:ate-clt}
Under the conditions of Theorem~\ref{thm:ate-exact} and Assumption \ref{ass:ate-asymptotic},
\begin{align*}
\frac{\widehat\Delta_F-\Delta_F}
{\sqrt{\Var_{\aA,\q}(\widehat\Delta_F)}}\Longrightarrow N(0,1).
\end{align*}
Let $S_{\tau,F}^{2,\star}=\lim_n S_{\tau,F}^2$. Standardization by
$\sqrt{\widehat V_F}$ gives a limit $N(0,\kappa^2)$, where
$\kappa^2=\sigma^2/(\sigma^2+S_{\tau,F}^{2,\star})\in(0,1]$. Consequently,
the usual two-sided Wald interval has asymptotic coverage at least
its nominal level, with equality when $S_{\tau,F}^{2,\star}=0$.
\end{theorem}

Theorem~\ref{thm:ate-clt} provides a practical procedure
for inference on the ATE using the observed weighted
outcomes and their within-arm sample variances. In particular,
it does not require separate estimation of assignment
variance and measurement variance, or reconstruction of
the underlying quantum states. As in classical finite-population
inference \citep{LiDing2017}, the asymptotic conservativeness
of the confidence interval is governed by heterogeneity
in the unit-level treatment effects, which in our setting
are defined in terms of expected measurement outcomes.
Thus, despite the additional randomness arising from quantum
measurements, inference retains the familiar form of the
Neyman approach.

\subsection{Confidence sets with incomplete measurements}
\label{sec:est-confidence}

When $F\not\in \Vv_s$ or $F\not\in \Vv_{s'}$, we obtain confidence sets by combining
the state constraints with confidence regions for the measured probabilities.
For $a\in\{s,s'\}$, let $\mathcal P_{a,n}$ be such a region for $p_a$
and set $\Cc_{a,n}=\{\rho\in\Dd_d:\Aa_a(\rho)\in\mathcal P_{a,n}\}$.
Define $\ell_{F,n}(a)=\inf_{\rho\in\Cc_{a,n}}\tr(F\rho)$ and $u_{F,n}(a)=\sup_{\rho\in\Cc_{a,n}}\tr(F\rho)$. If $\Cc_{a,n}$ is empty, we set $\ell_{F,n}(a)$ and
$u_{F,n}(a)$ equal to the smallest and largest eigenvalues
of $F$, respectively.

\begin{theorem}[Simultaneous confidence-region inversion for the ATE]
\label{thm:ate-ci}
For any pair of random probability regions $\mathcal P_{s,n}$
and $\mathcal P_{s',n}$, the intervals $\mathcal I_{F,n}
=[\ell_{F,n}(s)-u_{F,n}(s'),u_{F,n}(s)-\ell_{F,n}(s')]$
satisfy
\begin{align*}
\Pp_{\aA,\q}\{\Delta_F(s,s')\in\mathcal I_{F,n}
\text{ for all }F\in\Hh_d\}
\ge\Pp_{\aA,\q}\{p_s\in\mathcal P_{s,n},\ p_{s'}\in\mathcal P_{s',n}\}.
\end{align*}
Thus, if the two regions jointly cover their true probability
vectors with probability at least $1-\alpha$, the intervals
simultaneously cover the ATEs for all $F\in\Hh_d$ with
probability at least $1-\alpha$. The same conclusion holds
asymptotically under asymptotic joint coverage.
\end{theorem}

Whenever both regions cover their true probability vectors,
every pair of states compatible with these vectors remains
feasible. Using the same two regions for all observables,
we therefore obtain intervals $\mathcal I_{F,n}$ that
simultaneously contain the entire identified sets in
Corollary~\ref{cor:contrast-bounds} for all $F\in\Hh_d$.

One practical way to construct $\mathcal P_{a,n}$ is to
combine Bonferroni-adjusted Wald confidence intervals for
the individual measurement probabilities. Under the
conditions given in Supplementary
Section~C.9, allocating an error
probability of $\alpha/2$ to each treatment ensures
asymptotic simultaneous coverage of at least $1-\alpha$.
For the resulting rectangular probability regions, the
optimization problems defining the confidence-set endpoints
are semidefinite programs. Supplementary
Sections~C.8--%
C.9 provide the corresponding
single-treatment result and details of the construction.

\section{Numerical experiments}
\label{sec:numerical}

We conduct two numerical experiments to illustrate the
identification of target
quantities from incomplete measurements and design-based
inference in the presence of quantum-measurement randomness.
The design-based experiment uses 5,000 Monte Carlo
repetitions per sample size, and the confidence-set experiment
uses 2,000. In all experiments, measurement outcomes are
generated according to their Born distributions.
Table~\ref{tab:numerical-summary} reports selected results,
with further details and numerical diagnostics provided in
Supplementary Section~D.
We also conduct a Bell--CHSH numerical experiment to illustrate
the detection of CHSH violations from randomized data; details
are provided in Supplementary Section~D.1.

\subsection{Partial identification with incomplete measurements}
\label{sec:num-id}

The first experiment examines how the oracle-identified interval
varies with measurement alignment and the quantum state.
We also assess confidence sets that account for the estimation
of measurement probabilities from finite samples.
Following Example~\ref{ex:qubit-boundary}, we consider a qubit
state $\rho$ with Bloch vector $(x,y,z)$.
The experiment measures $\sigma_z$ and records outcomes
$+1$ and $-1$, with $p_Z(+1)=(1+z)/2$ denoting the probability
of recording $+1$.
The target is the probability of obtaining $+1$ under the
measurement associated with observable
$F_a=\sin\phi\cdot \sigma_x+\cos\phi\cdot \sigma_z$,
where $a=(\sin\phi,0,\cos\phi)$ makes an angle $\phi$ with
the $Z$ axis. This target probability is $p_a(+1)
=\tr\left\{(\Id+F_a)\rho/2\right\}
=(1+\sin\phi\cdot x+\cos\phi\cdot z)/2$.

\begin{figure}[t]
\centering
\includegraphics[width=0.55\linewidth]{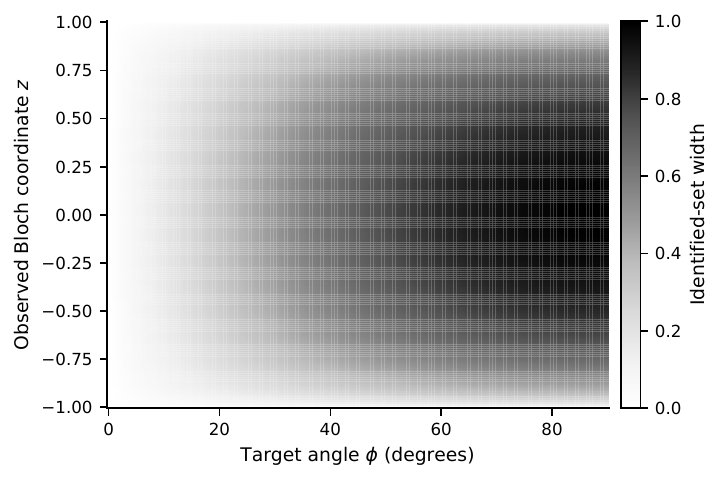}
\caption{Oracle identified-set width when only $Z$ is measured, for target angle $\phi$ to the $Z$ axis and average-state coordinate $z$.}
\label{fig:numerical-geometry}
% Alt text: Heatmap: identified intervals widen with $\phi$ and narrow with $|z|$.
\end{figure}

When the population quantity $p_Z(+1)$ is known, it determines $z$, while the
unmeasured coordinates satisfy $x^2+y^2\le1-z^2$.
Applying Example~\ref{ex:qubit-boundary} gives the oracle
identified interval $[L_a(z),U_a(z)]$, with width
$\sin\phi\sqrt{1-z^2}$.
Figure~\ref{fig:numerical-geometry} illustrates how this width
varies with $\phi$ and $z$. The interval narrows as the target
measurement direction approaches the measured $Z$ direction.
It also narrows as $|z|$ approaches one, because the
positive-semidefinite constraint increasingly restricts the
unmeasured coordinates.

To examine finite-sample inference when $p_Z(+1)$ is estimated from data, we let all experimental
units have the pure state with Bloch vector
$(\sin\phi,0,\cos\phi)$. The true target probability is
$p_a(+1)=1$, and the oracle identified interval is
$[\cos^2\phi,1]$.
For $\phi\in\{30^\circ,45^\circ,60^\circ\}$ and
$n\in\{100,250,500,1000\}$, each repetition generates
$n$ outcomes from the $\sigma_z$ measurement.
Since all units are prepared in the same state and measured
independently, the number of $+1$ outcomes is binomial with
parameters $n$ and $p_Z(+1)$. We use this count to construct
an exact 95\% Clopper--Pearson interval for $p_Z(+1)$.
Using the confidence-region inversion in
Section~\ref{sec:est-confidence}, we then minimize and maximize
$p_a(+1)$ over density matrices whose $Z$-measurement
probability lies in this interval.
The resulting confidence set incorporates the finite-sample
uncertainty of estimating $p_Z(+1)$ into the bounds
on the target probability.

Table~\ref{tab:numerical-summary} (Panel A) shows that, for
each target direction, the mean confidence-set width decreases
toward the oracle width $\sin^2\phi$ as the sample size
increases. Larger angles yield wider oracle intervals,
while the additional width due to estimating $p_Z(+1)$
diminishes with the sample size.
The empirical coverage of the true target value $p_a(+1)=1$
is consistent with the coverage of the underlying
Clopper--Pearson intervals, illustrating the validity of
the confidence-region inversion.

\subsection{Design-based inference with measurement randomness}
\label{sec:num-randomization}

The second experiment examines the finite-sample performance
of the estimation and inference procedures developed in
Section~\ref{sec:est-var}. For $n\in\{100,200,500,1000,2000\}$, define
$u_i=2(i-1/2)/n-1$ and set
$\mu_i(0)=-0.20+0.50u_i$,
$\mu_i(1)=0.30+0.20u_i$. 
The potential states under the two treatments are
$\rho_i(a)=\{\Id+\mu_i(a)\sigma_z\}/2$ for 
$a\in\{0,1\}.$
These states are held fixed across Monte Carlo repetitions.
In each repetition, complete randomization assigns half
of the units to each treatment, followed by a single
projective $Z$ measurement on each unit.
The target observable is $F=\sigma_z$ and  $\mu_i(a)$ is
the expected measurement outcome of unit $i$ under
treatment $a$. The corresponding measurement variance is
$v_i(a)=1-\mu_i(a)^2$, and the ATE is
$\Delta_{F}(1,0)=0.5$. This setting incorporates
both heterogeneity in the unit-level expected treatment
effects and randomness in the measurement outcomes.

The results in Table~\ref{tab:numerical-summary} (Panel B) show that the
empirical variance of the treatment-effect estimates across
Monte Carlo repetitions (Monte Carlo variance) agrees closely
with the exact finite-population variance in
\eqref{eq:ate-exact-var} (Exact variance).
The Monte Carlo average of the Neyman variance estimates
(Average $\widehat V_F$) also agrees closely with its
theoretical expectation $\Ee_{\aA,\q}(\widehat V_F)$ from
Theorem~\ref{thm:ate-exact}.
This expectation exceeds the exact variance by
$S_{\tau,F}^2/n$, explaining the small upward difference
between Average $\widehat V_F$ and Exact variance.
Coverage reports the proportion of repetitions in which
the two-sided 95\% Wald confidence interval contains the
true ATE of $0.5$. The coverage probabilities are close
to the nominal level. These results
illustrate the applicability of the proposed Neyman
inference procedure to randomized quantum experiments
with heterogeneous potential states and substantial
measurement randomness.

\begin{table}[htbp]
\caption{Selected finite-sample results for partial identification
and design-based inference.}
\label{tab:numerical-summary}
\centering
\small
\textit{Panel A: confidence-set inversion with only the $Z$ measurement}\\[0.3ex]
\begin{tabular}{crrrr}
\toprule
$\phi$ & $n$ & Oracle width & Mean confidence width & Coverage \\
\midrule
$30^\circ$ & 100  & 0.2500 & 0.3509 & 0.9810 \\
            & 1000 & 0.2500 & 0.2791 & 0.9640 \\
$45^\circ$ & 100  & 0.5000 & 0.6059 & 0.9630 \\
            & 1000 & 0.5000 & 0.5321 & 0.9580 \\
$60^\circ$ & 100  & 0.7500 & 0.8335 & 0.9630 \\
            & 1000 & 0.7500 & 0.7767 & 0.9535 \\
\bottomrule
\end{tabular}

\vspace{1.8ex}
\textit{Panel B: design-based inference}\\[0.3ex]
\begin{tabular}{rccccc}
\toprule
$n$
& \shortstack{Monte Carlo\\variance}
& \shortstack{Exact\\variance}
& \shortstack{Average\\$\widehat V_F$}
& $\Ee_{\aA,\q}(\widehat V_F)$
& Coverage \\
\midrule
100  & 0.03670 & 0.03712 & 0.03743 & 0.03742 & 0.9544 \\
200  & 0.01947 & 0.01855 & 0.01869 & 0.01870 & 0.9354 \\
1000 & 0.00372 & 0.00371 & 0.00374 & 0.00374 & 0.9504 \\
2000 & 0.00181 & 0.00186 & 0.00187 & 0.00187 & 0.9480 \\
\bottomrule
\end{tabular}
\end{table}

\section{Discussion}
\label{sec:discussion}

To our knowledge, this paper provides the first quantum potential-outcome
framework for identification and estimation of treatment effects in randomized quantum experiments. By representing
potential responses through quantum states, the framework
accommodates correlations that are incompatible with the
classical simultaneous local potential-outcome representation.
At the same time, the common quantum state provides a
physically grounded structure linking outcome distributions
under different measurement settings. This structure allows
us to learn about treatment effects even when the measurement
associated with the target observable is not performed.
The resulting identification and inference theory distinguishes
uncertainty due to incomplete measurements from sampling
uncertainty and extends the familiar Neyman approach to
account for intrinsic quantum-measurement randomness.

Several extensions warrant further investigation. One direction
is to study causal effects in quantum experiments involving
sequential treatments and measurements, where a measurement
may itself alter the state of the system and thereby affect
subsequent responses. Another direction is optimal experimental
design. In quantum experiments, the choice of measurement
settings determines not only the precision of treatment-effect
estimation but also whether the target effect is identified.
Jointly optimizing measurement selection and sample allocation
may therefore improve both identification and estimation.
We leave these extensions for future work.

\section*{Funding}
This research is partially supported by the National Natural Science Foundation of China (No. 12292981), the National Key Research and Development Program of China (No. 2022YFA1003801), the Fundamental and Interdisciplinary Disciplines Breakthrough Plan of the Ministry of Education of China (No. JYB2025XDXM118), the New Cornerstone Science Foundation through the Xplorer Prize, the Fundamental Research Funds for the Central Universities (LMEQF) and the LMAM.

\bibliographystyle{abbrvnat}
\bibliography{references}

@article{Neyman1990,
  author = {Neyman, Jerzy and Dabrowska, Dorota M. and Speed, T. P.},
  title = {On the Application of Probability Theory to Agricultural Experiments. Essay on Principles. Section 9},
  journal = {Statistical Science},
  year = {1990},
  volume = {5},
  number = {4},
  pages = {465--472},
  doi = {10.1214/ss/1177012031}
}

@article{Rubin1974,
  author = {Rubin, Donald B.},
  title = {Estimating Causal Effects of Treatments in Randomized and Nonrandomized Studies},
  journal = {Journal of Educational Psychology},
  year = {1974},
  volume = {66},
  number = {5},
  pages = {688--701},
  doi = {10.1037/h0037350}
}

@article{Holland1986,
  author = {Holland, Paul W.},
  title = {Statistics and Causal Inference},
  journal = {Journal of the American Statistical Association},
  year = {1986},
  volume = {81},
  number = {396},
  pages = {945--960},
  doi = {10.1080/01621459.1986.10478354}
}

@book{ImbensRubin2015,
  author = {Imbens, Guido W. and Rubin, Donald B.},
  title = {Causal Inference for Statistics, Social, and Biomedical Sciences: An Introduction},
  publisher = {Cambridge University Press},
  address = {Cambridge},
  year = {2015}
}

@article{DingDasgupta2016,
  author = {Ding, Peng and Dasgupta, Tirthankar},
  title = {A Potential Tale of Two-by-Two Tables from Completely Randomized Experiments},
  journal = {Journal of the American Statistical Association},
  year = {2016},
  volume = {111},
  number = {513},
  pages = {157--168},
  doi = {10.1080/01621459.2014.995796}
}

@article{LiDing2017,
  author = {Li, Xinran and Ding, Peng},
  title = {General Forms of Finite Population Central Limit Theorems with Applications to Causal Inference},
  journal = {Journal of the American Statistical Association},
  year = {2017},
  volume = {112},
  number = {520},
  pages = {1759--1769},
  doi = {10.1080/01621459.2017.1295865}
}

@article{Bell1964,
  author = {Bell, John S.},
  title = {On the {Einstein Podolsky Rosen} Paradox},
  journal = {Physics Physique Fizika},
  year = {1964},
  volume = {1},
  pages = {195--200},
  doi = {10.1103/PhysicsPhysiqueFizika.1.195}
}

@article{Bell1976,
  author  = {Bell, John S.},
  title   = {The Theory of Local Beables},
  journal = {Epistemological Letters},
  year    = {1976},
  volume  = {9},
  pages   = {11--24}
}

@article{CHSH1969,
  author = {Clauser, John F. and Horne, Michael A. and Shimony, Abner and Holt, Richard A.},
  title = {Proposed Experiment to Test Local Hidden-Variable Theories},
  journal = {Physical Review Letters},
  year = {1969},
  volume = {23},
  number = {15},
  pages = {880--884},
  doi = {10.1103/PhysRevLett.23.880}
}

@article{Fine1982,
  author = {Fine, Arthur},
  title = {Hidden Variables, Joint Probability, and the {Bell} Inequalities},
  journal = {Physical Review Letters},
  year = {1982},
  volume = {48},
  number = {5},
  pages = {291--295},
  doi = {10.1103/PhysRevLett.48.291}
}

@article{Gill2014,
  author = {Gill, Richard D.},
  title = {Statistics, Causality and {Bell's} Theorem},
  journal = {Statistical Science},
  year = {2014},
  volume = {29},
  number = {4},
  pages = {512--528},
  doi = {10.1214/14-STS490}
}

@article{RobinsVanderWeeleGill2015,
  author = {Robins, James M. and VanderWeele, Tyler J. and Gill, Richard D.},
  title = {A Proof of {Bell's} Inequality in Quantum Mechanics Using Causal Interactions},
  journal = {Scandinavian Journal of Statistics},
  year = {2015},
  volume = {42},
  number = {2},
  pages = {329--335},
  doi = {10.1111/sjos.12089}
}

@article{WangZhang2025,
  author = {Wang, Yuhao and Zhang, Xingjian},
  title = {A Quantum Experiment with Joint Exogeneity Violation},
  journal = {arXiv:2507.22747},
  year = {2025},
  eprint = {2507.22747},
  archivePrefix = {arXiv}
}

@article{BarndorffGillJupp2003,
  author = {Barndorff-Nielsen, Ole E. and Gill, Richard D. and Jupp, Peter E.},
  title = {On Quantum Statistical Inference},
  journal = {Journal of the Royal Statistical Society: Series B},
  year = {2003},
  volume = {65},
  number = {4},
  pages = {775--804},
  doi = {10.1111/1467-9868.00415}
}

@article{ArtilesGillGuta2005,
  author = {Artiles, Luis M. and Gill, Richard D. and Gu{\c{t}}{\u{a}}, M\u{a}d\u{a}lin I.},
  title = {An Invitation to Quantum Tomography},
  journal = {Journal of the Royal Statistical Society: Series B},
  year = {2005},
  volume = {67},
  number = {1},
  pages = {109--134},
  doi = {10.1111/j.1467-9868.2005.00491.x}
}

@article{CaiEtAl2016,
  author = {Cai, T. Tony and Kim, Donggyu and Wang, Yazhen and Yuan, Ming and Zhou, Harrison H.},
  title = {Optimal Large-Scale Quantum State Tomography with {Pauli} Measurements},
  journal = {The Annals of Statistics},
  year = {2016},
  volume = {44},
  number = {2},
  pages = {682--712},
  doi = {10.1214/15-AOS1382}
}

@article{WangLiu2022,
  author = {Wang, Yazhen and Liu, Hongzhi},
  title = {Quantum Computing in a Statistical Context},
  journal = {Annual Review of Statistics and Its Application},
  year = {2022},
  volume = {9},
  pages = {479--504},
  doi = {10.1146/annurev-statistics-042720-024040}
}

@article{LahiryNussbaum2024,
  author = {Lahiry, Samriddha and Nussbaum, Michael},
  title = {Minimax Estimation of Low-Rank Quantum States and Their Linear Functionals},
  journal = {Bernoulli},
  year = {2024},
  volume = {30},
  number = {1},
  pages = {610--635},
  doi = {10.3150/23-BEJ1610}
}

@article{GuhneEtAl2023,
  author = {G{\"u}hne, Otfried and Haapasalo, Erkka and Kraft, Tristan and Pellonp{\"a}{\"a}, Juha-Pekka and Uola, Roope},
  title = {Colloquium: Incompatible Measurements in Quantum Information Science},
  journal = {Reviews of Modern Physics},
  year = {2023},
  volume = {95},
  number = {1},
  pages = {011003},
  doi = {10.1103/RevModPhys.95.011003}
}

@article{CostaShrapnel2016,
  author = {Costa, Fabio and Shrapnel, Sally},
  title = {Quantum Causal Modelling},
  journal = {New Journal of Physics},
  year = {2016},
  volume = {18},
  number = {6},
  pages = {063032},
  doi = {10.1088/1367-2630/18/6/063032}
}

@article{AllenEtAl2017,
  author = {Allen, John-Mark A. and Barrett, Jonathan and Horsman, Dominic C. and Lee, Ciar{\'a}n M. and Spekkens, Robert W.},
  title = {Quantum Common Causes and Quantum Causal Models},
  journal = {Physical Review X},
  year = {2017},
  volume = {7},
  pages = {031021},
  doi = {10.1103/PhysRevX.7.031021}
}

@article{BarrettLorenzOreshkov2019,
  author = {Barrett, Jonathan and Lorenz, Robin and Oreshkov, Ognyan},
  title = {Quantum Causal Models},
  journal = {arXiv:1906.10726},
  year = {2019},
  eprint = {1906.10726},
  archivePrefix = {arXiv}
}

@article{SureshFrembsCavalcanti2023,
  author = {Kooderi Suresh, Ardra and Frembs, Markus and Cavalcanti, Eric G.},
  title = {A Semantics for Counterfactuals in Quantum Causal Models},
  journal = {New Journal of Physics},
  year = {2026},
  volume = {28},
  pages = {064514},
  doi = {10.1088/1367-2630/ae78f6}
}

@article{ChenEtAl2013,
  author  = {Chen, Jianxin and Dawkins, Hillary and Ji, Zhengfeng and Johnston, Nathaniel and Kribs, David and Shultz, Frederic and Zeng, Bei},
  title   = {Uniqueness of quantum states compatible with given measurement results},
  journal = {Physical Review A},
  volume  = {88},
  pages   = {012109},
  year    = {2013},
  doi     = {10.1103/PhysRevA.88.012109}
}

@article{KalevKosutDeutsch2015,
  author  = {Kalev, Amir and Kosut, Robert L. and Deutsch, Ivan H.},
  title   = {Quantum tomography protocols with positivity are compressed sensing protocols},
  journal = {npj Quantum Information},
  volume  = {1},
  pages   = {15018},
  year    = {2015},
  doi     = {10.1038/npjqi.2015.18}
}

@article{BaldwinDeutschKalev2016,
  author  = {Baldwin, Charles H. and Deutsch, Ivan H. and Kalev, Amir},
  title   = {Strictly-complete measurements for bounded-rank quantum-state tomography},
  journal = {Physical Review A},
  volume  = {93},
  pages   = {052105},
  year    = {2016},
  doi     = {10.1103/PhysRevA.93.052105}
}

@article{RobinsGreenland1989,
  author  = {Robins, James M. and Greenland, Sander},
  title   = {The probability of causation under a stochastic model for individual risk},
  journal = {Biometrics},
  volume  = {45},
  number  = {4},
  pages   = {1125--1138},
  year    = {1989},
  doi     = {10.2307/2531765}
}

@misc{Yang2025,
  author       = {Yang, Yukai},
  title        = {Design-Based Inference under Random Potential Outcomes via {Riesz} Representation},
  year         = {2025},
  eprint       = {2505.01324v1},
  note         = {arXiv:2505.01324v1},
  archivePrefix= {arXiv},
  primaryClass = {stat.ME}
}

@article{WoodSpekkens2015,
  author = {Wood, Christopher J. and Spekkens, Robert W.},
  title = {The Lesson of Causal Discovery Algorithms for Quantum Correlations: Causal Explanations of {Bell}-Inequality Violations Require Fine-Tuning},
  journal = {New Journal of Physics},
  year = {2015},
  volume = {17},
  number = {3},
  pages = {033002},
  doi = {10.1088/1367-2630/17/3/033002}
}

@article{Cavalcanti2018,
  author = {Cavalcanti, Eric G.},
  title = {Classical Causal Models for {Bell} and {Kochen--Specker} Inequality Violations Require Fine-Tuning},
  journal = {Physical Review X},
  year = {2018},
  volume = {8},
  number = {2},
  pages = {021018},
  doi = {10.1103/PhysRevX.8.021018}
}

@article{PearlCavalcanti2021,
  author = {Pearl, Jason C. and Cavalcanti, Eric G.},
  title = {Classical Causal Models Cannot Faithfully Explain {Bell} Nonlocality or {Kochen--Specker} Contextuality in Arbitrary Scenarios},
  journal = {Quantum},
  year = {2021},
  volume = {5},
  pages = {518},
  doi = {10.22331/q-2021-08-05-518}
}

@article{HutterEtAl2023,
  author = {Hutter, Lucas and Chaves, Rafael and Nery, Ranieri Vieira and Moreno, George and Brod, Daniel Jost},
  title = {Quantifying quantum causal influences},
  journal = {Physical Review A},
  year = {2023},
  volume = {108},
  number = {2},
  pages = {022222},
  doi = {10.1103/PhysRevA.108.022222}
}

@article{ChiribellaGoswami2025,
  author = {Chiribella, Giulio and Goswami, Kaumudibikash},
  title = {Maximum and Minimum Causal Effects of Physical Processes},
  journal = {PRX Quantum},
  year = {2025},
  volume = {6},
  number = {2},
  pages = {020335},
  doi = {10.1103/PRXQuantum.6.020335}
}

@article{FriendKissinger2024,
  author = {Friend, Isaac and Kissinger, Aleks},
  title = {Identification of causal influences in quantum processes},
  journal = {Physical Review A},
  year = {2024},
  volume = {109},
  number = {4},
  pages = {042214},
  doi = {10.1103/PhysRevA.109.042214}
}

@inproceedings{BarrettFriendKissinger2025,
  author = {Barrett, Jonathan and Friend, Isaac and Kissinger, Aleks},
  title = {Quantum and Classical {Markovian} Graphical Causal Models and Their Identification},
  booktitle = {33rd EACSL Annual Conference on Computer Science Logic (CSL 2025)},
  series = {Leibniz International Proceedings in Informatics (LIPIcs)},
  volume = {326},
  pages = {48:1--48:23},
  publisher = {Schloss Dagstuhl--Leibniz-Zentrum f{\"u}r Informatik},
  year = {2025},
  doi = {10.4230/LIPIcs.CSL.2025.48}
}

@article{ChavesEtAl2018,
  author = {Chaves, Rafael and Carvacho, Gonzalo and Agresti, Iris and {Di Giulio}, Valerio and Aolita, Leandro and Giacomini, Sandro and Sciarrino, Fabio},
  title = {Quantum violation of an instrumental test},
  journal = {Nature Physics},
  year = {2018},
  volume = {14},
  pages = {291--296},
  doi = {10.1038/s41567-017-0008-5}
}

@article{GachechiladzeEtAl2020,
  author = {Gachechiladze, Mariami and Miklin, Nikolai and Chaves, Rafael},
  title = {Quantifying Causal Influences in the Presence of a Quantum Common Cause},
  journal = {Physical Review Letters},
  year = {2020},
  volume = {125},
  number = {23},
  pages = {230401},
  doi = {10.1103/PhysRevLett.125.230401}
}

@article{AgrestiEtAl2022,
  author = {Agresti, Iris and Poderini, Davide and Polacchi, Beatrice and Miklin, Nikolai and Gachechiladze, Mariami and Suprano, Alessia and Polino, Emanuele and Milani, Giorgio and Carvacho, Gonzalo and Chaves, Rafael and Sciarrino, Fabio},
  title = {Experimental test of quantum causal influences},
  journal = {Science Advances},
  year = {2022},
  volume = {8},
  number = {8},
  pages = {eabm1515},
  doi = {10.1126/sciadv.abm1515}
}

@article{RiedEtAl2015,
  author = {Ried, Katja and Agnew, Megan and Vermeyden, Lydia and Janzing, Dominik and Spekkens, Robert W. and Resch, Kevin J.},
  title = {A quantum advantage for inferring causal structure},
  journal = {Nature Physics},
  year = {2015},
  volume = {11},
  pages = {414--420},
  doi = {10.1038/nphys3266}
}

@article{HensenEtAl2015,
  author = {Hensen, B. and Bernien, H. and Dr{\'e}au, A. E. and Reiserer, A. and Kalb, N. and Blok, M. S. and Ruitenberg, J. and Vermeulen, R. F. L. and Schouten, R. N. and Abell{\'a}n, C. and Amaya, W. and Pruneri, V. and Mitchell, M. W. and Markham, M. and Twitchen, D. J. and Elkouss, D. and Wehner, S. and Taminiau, T. H. and Hanson, R.},
  title = {Loophole-free {Bell} inequality violation using electron spins separated by 1.3 kilometres},
  journal = {Nature},
  year = {2015},
  volume = {526},
  pages = {682--686},
  doi = {10.1038/nature15759}
}

@article{WolfeEtAl2021,
  author = {Wolfe, Elie and Pozas-Kerstjens, Alejandro and Grinberg, Matan and Rosset, Denis and Ac{\'i}n, Antonio and Navascu{\'e}s, Miguel},
  title = {Quantum inflation: A general approach to quantum causal compatibility},
  journal = {Physical Review X},
  year = {2021},
  volume = {11},
  number = {2},
  pages = {021043},
  doi = {10.1103/PhysRevX.11.021043}
}

\end{document}